\documentclass{article}

\usepackage[final]{neurips_2024}

\usepackage[utf8]{inputenc} 
\usepackage[T1]{fontenc}    
\usepackage{hyperref,graphicx}       
\usepackage{url,amsthm,amsmath}            
\usepackage{booktabs}       
\usepackage{amsfonts}       
\usepackage{nicefrac}       
\usepackage{microtype}      
\usepackage{xcolor}         
\setcitestyle{aysep={,}}

\newcommand\norm[1]{\left\lVert#1\right\rVert}

\newtheorem{theorem}{Theorem}
\newtheorem*{theorem*}{Theorem}

\theoremstyle{definition}

\theoremstyle{remark}

\title{Rubik’s Cube Scrambling: 3, 9, and 27}

\author{%
  Yanlin Qu\\
  The Chinese University of Hong Kong, Shenzhen\\
  \texttt{quyanlin@cuhk.edu.cn}
}

\begin{document}

\maketitle

\begin{abstract}
Starting from a solved $3\times3\times3$ Rubik's Cube, let $X_n$ be its configuration after $n$ random moves (in the half-turn metric) and $d_n$ be the total variation distance between the law of $X_n$ and the limiting uniform distribution. We show that
the spectral gap is
\[
1-\lim_{n\rightarrow\infty}d_n^{1/n}=1/9,
\]
i.e., the relaxation time is $9$.
We also derive upper and lower bounds on \(d_n\) that can be accurately estimated by Monte Carlo simulation (e.g., on a MacBook Pro). 
The lower bound on $d_{26}$ is estimated to be 0.2733 (SE 0.0018).
The upper bound on $d_{27}$ is estimated to be 0.2357 (SE 0.0018).
We therefore conclude, with confidence at least $1-10^{-13}$, that the mixing time is
\[
\min\{n:d_n\leq1/4\}=27.
\]
This work was developed in collaboration with GPT-6.3 Astra in persistent mode.
We used Lean to verify the reduction of the spectral problem to finite computations and the two inequalities underlying the Monte Carlo estimates.
\end{abstract}

\section{The 3}
\label{sec_3}
The Rubik's Cube ($3\times3\times3$ by default) is a classic combinatorial puzzle with approximately 43 quintillion possible
configurations. In this paper, we answer the following question.
\begin{quote}
\itshape
How many moves are required to sufficiently scramble a solved cube?
\end{quote}
To scramble a solved cube, we repeatedly choose one of the six faces and turn it $90^\circ$, $180^\circ$, or $270^\circ$ clockwise. The faces are labeled U (up), D (down), F (front), B (back), L (left), and R (right), while the angles are labeled 1 ($90^\circ$), 2 ($180^\circ$), and 3 ($270^\circ$). The 18 possible moves are
\[
\text{U1, U2, U3, D1, D2, D3, F1, F2, F3, B1, B2, B3, L1, L2, L3, R1, R2, R3.}
\]
For example, R3 turns the right face $270^\circ$ clockwise. Each of the 18 moves is equally likely at every step, independently of previous moves. 
Let $f_1,f_2,...$ denote these iid random moves.
The scrambling process $X=(X_n:n\geq0)$ starting from the solved state $o$ is given by
\[
X_0=o,\qquad X_{n+1}=f_{n+1}(X_n),\qquad n\geq0.
\]
This is a finite-state Markov chain on the state space $\mathcal{X}$ consisting of all configurations reachable from $o$, with
\[
N=|\mathcal{X}|=\frac{8!\times12!\times3^8\times2^{12}}{3\times2\times2}\approx 4.3\times 10^{19}.
\]
It is straightforward to verify that the chain is irreducible,
aperiodic, and reversible with respect to the uniform distribution,
so
\[
X_n\Rightarrow X_\infty\sim\mathrm{Uniform}(\mathcal{X})
\qquad\text{as }n\rightarrow\infty.
\]
Let $p_n(x)=P(X_n=x)$. The total variation (TV) distance between $X_n$ and $X_\infty$ is
\[
d_n=\mathrm{TV}(X_n,X_\infty)=(1/2)\sum_{x\in \mathcal{X}}|p_n(x)-1/N|=\max_{A\subseteq\mathcal{X}}\{P(X_n\in A)-P(X_\infty\in A)\}.
\]
In this paper, we study the decay of $d_n$ in two regimes.
In the asymptotic regime,
we use group representation theory and exact matrix computations
to determine the spectral gap
\[
\gamma=1-\lim_{n\rightarrow\infty}d_n^{1/n}=1/9.
\]
In the finite-time regime,
we derive upper and lower bounds on $d_n$ by counting solutions
and estimate these bounds by Monte Carlo simulation.
We conclude, with confidence at least $1-10^{-13}$, that
the mixing time is
\[
t_\text{mix}=t_\text{mix}(1/4)=\min\{n:d_n\leq1/4\}=27.
\]
This result builds on \citet{qu2024rubik}, who used the \emph{length} of a shortest solution
to estimate a lower bound on $d_{25}$ and concluded that $t_\text{mix}\geq26$.
Here we use the \emph{number} of solutions of a given length to derive both bounds on $d_n$.

\section{The 9}
\label{sec_9}
\begin{theorem}
\label{thm_gap}
    The spectral gap of the scrambling process is $1/9$, i.e., the relaxation time is $9$.
\end{theorem}
\begin{proof}
Let $P$ be the symmetric transition matrix with real eigenvalues $1=\lambda_1>\lambda_2\geq\cdots\geq\lambda_N$.
Let $\lambda_*=\max_{i\geq2}|\lambda_i|$.
For any function $u$ on $\mathcal{X}$, write
$(Pu)(x)=\mathbb{E}[u(X_{n+1})\mid X_n=x]$ for any $n$ with $p_n(x)>0$.
Identify $\mathcal X$ with the group $G$ generated by the face turns, so a move $f$ sends $x$ to $fx$.
For $n\geq1$, let $A=(P-\Pi)^n=P^n-\Pi$, where $\Pi(x,y)=1/N$.
Since $P^n(x,y)=p_n(yx^{-1})$, each row of $P^n$ is a permutation of $p_n$. Thus
\[
\norm{A}_{\infty\to\infty}
=\max_{u\neq0}\frac{\norm{Au}_\infty}{\norm{u}_\infty}
=\max_i\sum_j|A_{ij}|
=2d_n,
\]
and
\[
\norm{A}_{2\to2}
=\max_{u\neq0}\frac{\norm{Au}_2}{\norm{u}_2}
=\max_{i\geq2}|\lambda_i|^n
=\lambda_*^n.
\]
By equivalence of norms in finite dimensions,
\[
\lim_{n\to\infty}d_n^{1/n}=\lambda_*.
\]
It remains to prove that $\lambda_*=8/9$.

Consider the edge with stickers $a$ and $b$ initially on U and F, respectively. Set $u(x)=1$ if $a$ is on $U$ or $D$, $-1$ if $b$ is on $U$ or $D$, and $0$ otherwise. When $u(x)=1$, only the two quarter turns of the face containing $b$ change the value, both to $0$. The case of $u(x)=-1$ is symmetric. When $u(x)=0$, two moves bring $a$ to $U$ or $D$ and two bring $b$ there. Thus, in the order of $1,0,-1$, the transition matrix of $u(X_n)$ satisfies
\[
\begin{pmatrix}
    16/18&2/18&0\\
    2/18&14/18&2/18\\
    0&2/18&16/18
\end{pmatrix}
\begin{pmatrix}
    1\\
    0\\
    -1
\end{pmatrix}
=\frac{8}{9}
\begin{pmatrix}
    1\\
    0\\
    -1
\end{pmatrix}.
\]
It follows that
\[
(Pu)(x)=\mathbb{E}[u(X_{n+1})\mid u(X_n)=u(x)]=(8/9)u(x),
\]
and hence $\lambda_*\geq8/9$.

For each face $\phi$, let $A_\phi$ average the four rotations of $\phi$, including the identity. 
Composing with a rotation of $\phi$ permutes the four terms in the average, as does taking inverses. Thus $A_\phi^2=A_\phi=A_\phi^*$, i.e., $A_\phi$ is an orthogonal projection.
In the average $S$ of these six projections, the identity appears six times and each of the 18 moves once. Hence
\[
S=\frac16\sum_\phi A_\phi=\frac{6I+18P}{6\times4}=\frac{I+3P}{4}.
\]
Since $S$ is positive semidefinite, $\lambda_N\geq-1/3$. It remains to rule out an eigenvalue $\lambda$ of $P$ between $8/9$ and $1$.

Suppose there is such an eigenvalue, with a unit eigenvector $v$. Then
\[
Sv=sv,\qquad s=(1+3\lambda)/4>11/12.
\]
We first reduce the problem to walks using fewer faces. For two opposite faces $\phi,\psi$ and a third face $\theta$, let
\[
T=\{\phi,\psi,\theta\},\qquad
S_T=\frac{A_\phi+A_\psi+2A_\theta}{4}.
\]
The weight on $\theta$ is chosen so that, on averaging over the 12 triples, every ordered product of two distinct projections has the same coefficient in the second moment. Indeed, an opposite pair occurs four times with coefficient $1/16$ and an adjacent pair twice with coefficient $1/8$. Thus
\[
\operatorname{av}_T S_T=\frac{1}{12}\sum\nolimits_T S_T=S,\qquad
\operatorname{av}_T S_T^2=\frac{3S^2+S}{4},
\]
where we have used $A_\phi^2=A_\phi$. In particular,
\[
\operatorname{av}_T\left(\norm{S_Tv}^2-\frac{15}{16}\langle v,S_Tv\rangle\right)
=\frac{3s^2+s}{4}-\frac{15s}{16}
=\frac{s(12s-11)}{16}>0.
\]
Call each pair of opposite faces an axis. Each triple uses two axes, so the 12 triples fall into three groups of four. Relabeling the faces if necessary, we may assume that the four triples $\mathcal T$ in $\{\mathrm R,\mathrm L,\mathrm U,\mathrm D\}$ satisfy
\begin{equation}\label{eq:fourtest}
\operatorname{av}_{T\in\mathcal T}\norm{S_Tv}^2
>\frac{15}{16}\operatorname{av}_{T\in\mathcal T}\langle v,S_Tv\rangle.
\end{equation}

Let $M$ be the subgroup of $G$ generated by the turns of R, L, U and D. Each $g\in G$ acts on functions by $(gu)(x)=u(g^{-1}x)$. This action preserves inner products, and averaging the 18 moves gives $P$ since the inverse of each move is also a move.

Consider the action of $M$ on the $24\times12$ pairs $(c,e)$ consisting of a corner sticker and an edge position. Write $W_4$ for the vector space with orthonormal basis indexed by these pairs. Each move in $M$ simply permutes the basis vectors. This is a \emph{permutation representation} of $M$. A minimal nonzero invariant subspace is called an \emph{irreducible representation}. Since the orthogonal complement of an invariant subspace is also invariant, we can decompose either $W_4$ or the space of functions on $\mathcal X$ into an orthogonal sum of irreducible representations of $M$.

Both sides of \eqref{eq:fourtest} add over the irreducible components of $v$. Thus at least one component satisfies this inequality. The key fact is that the corresponding irreducible representation of $M$ must also occur in $W_4$, up to a change of basis.

Here is how we obtain this restriction. If the eigenvalues of each $S_T$ on this representation were at most $15/16$, then $S_T^2\leq(15/16)S_T$ since $S_T$ is positive semidefinite. This would contradict \eqref{eq:fourtest}. Thus some $S_T$ must have an eigenvalue greater than $15/16$. We can study $S_T$ by considering two pairs of faces, since
\[
S_T=\frac12\left(\frac{A_\phi+A_\theta}{2}+\frac{A_\psi+A_\theta}{2}\right).
\]
For two faces we count closed walks to bound the number of large eigenvalues and approximate the projection onto their eigenspaces. Applying this approximation to both terms shows that every irreducible representation of the three-face subgroup on which $S_T$ has an eigenvalue greater than $15/16$ occurs in a space $W_3$ of dimension $24\times10\times9+336=2\,496$. The first term counts a corner sticker and an ordered pair of distinct positions among the ten moving edges. The other $336=8!/120$ labels are cosets of the corner permutation group generated by two adjacent face turns.

On restriction to the three faces in $T$, our representation of $M$ therefore shares an irreducible component with $W_3$. Hence it occurs in the representation induced from $W_3$, with one copy for each of the 132 cosets. Testing \eqref{eq:fourtest} on this space leaves only irreducible representations occurring in $W_4$. Appendix~\ref{app:spectral} gives the details.

Projecting $W_4$ onto the summand just identified and mapping it onto its copy in the space of functions on $\mathcal X$ gives a linear map $J$ such that
\[
J(hw)=hJ(w)\quad(h\in M,\ w\in W_4),\qquad J^*v\ne0.
\]

We now bring back F and B. Take one copy of $W_4$ for each left coset $gM$, with one representative $g$ per coset, including the identity for $M$. Write $[g,w]$ for $w$ in that copy. If $fg=g'h$ with $h\in M$, let the move $f$ send $[g,w]$ to $[g',hw]$. This gives the \emph{induced representation} $\mathcal I=\operatorname{Ind}_M^G W_4$. The map
\[
\Phi:\mathcal I\longrightarrow\mathbb C^{\mathcal X},\qquad
\Phi[g,w]=gJ(w)
\]
commutes with each move, since $g'J(hw)=g'hJ(w)=fgJ(w)$. Let $P_{\mathcal I}$ be the average of the 18 moves on $\mathcal I$. Since both averages are self-adjoint, taking adjoints in $\Phi P_{\mathcal I}=P\Phi$ gives
\[
P_{\mathcal I}\Phi^*v=\Phi^*Pv=\lambda\Phi^*v.
\]
The component of $\Phi^*v$ at $M$ is $J^*v\ne0$, so $\lambda$ is an eigenvalue of $P_{\mathcal I}$.

To count the cosets, mark one of the two sticker slots at each edge position. Mark the slot on U or D whenever possible and the one on F or B otherwise. The turns of R, L, U and D preserve this marking. In fact, $M$ is its stabilizer, and the possible images are obtained by reversing the marks at any even number of positions (Appendix~\ref{sec:groups}). Hence there are $2^{11}$ cosets. We have reduced the size of the matrix from $N$ to
\[
24\times12\times2^{11}=589\,824.
\]
The vector $[g,w]$ for a basis pair $w=(c,e)$ is labeled by $(gc,ge,E)$, where $E$ is the even set of marks reversed by $g$.

It is easier to bound the number of large eigenvalues than to compute the eigenvalues themselves. Recall that the Chebyshev polynomial $T_m$ satisfies
\[
T_m(\cos\theta)=\cos(m\theta),\qquad T_m(\cosh\theta)=\cosh(m\theta).
\]
Thus $|T_m|$ is bounded by one on $[-1,1]$ and $T_m$ grows rapidly to the right of $1$. Let
\[
x(y)=\frac{48y-13}{29},\qquad
\rho=\frac{1333}{1500}<\frac89,\qquad
q(y)=\frac{T_{42}(x(y))}{T_{42}(x(\rho))}.
\]
The map $x$ takes $[-1/3,7/8]$ onto $[-1,1]$ and $T_{42}(x(\rho))>3700$. Hence $|q(y)|<1/3700$ on $[-1/3,7/8]$, while $q(y)\geq1$ for $y\geq\rho$.

Using the functions $E\mapsto(-1)^{|E\cap Z|}$ indexed by sets $Z$ of edge positions, we split $P_{\mathcal I}$ into 12 blocks (Appendix~\ref{sec:morefaces}). In each block remove the constants and the $8/9$ eigenvectors obtained from the edge calculation above. For the remaining matrix $B$ with eigenvalues $\mu_j$, counted with multiplicity, we have
\[
\#\{j:\mu_j\geq\rho\}
\leq\sum_j q(\mu_j)^2
=\operatorname{tr}(q(B)^*q(B))
=\sum_k\norm{q(B)e_k}^2,
\]
where the $e_k$ form an orthonormal basis. We bound the count one column at a time using $T_0=1$, $T_1(x)=x$ and $T_{m+1}(x)=2xT_m(x)-T_{m-1}(x)$. Appendix~\ref{sec:morefaces} describes how we remove the known eigenvectors and account for rounding. The resulting bound is less than $0.00483$ in each block. Each count is therefore zero, contradicting the presence of $\lambda\in(8/9,1)$. Hence $\lambda_*=8/9$ and $\gamma=1/9$.
\end{proof}

\section{The 27}
\label{sec_27}

Since one step averages 18 permutations of $p_n$, we have $d_{n+1}\leq d_n$ by the triangle inequality. Thus, to establish $t_\text{mix}=27$, it suffices to show that
\[
d_{26}>1/4\qquad\text{and}\qquad d_{27}\leq1/4.
\]
Directly replacing $p_n$ by its empirical distribution is of little use here. With $m$ samples, the empirical distribution assigns probability one to a set of at most $m$ configurations, so its TV distance from uniformity is at least $1-m/N$.

Let $C_n(x)$ be the number of solutions of $x$ in exactly $n$ moves. Reversing the order of the moves and inverting each move gives a one-to-one correspondence between these solutions and the $n$-move scrambles resulting in $x$. Thus
\[
p_n(x)=\frac{C_n(x)}{18^n},\qquad
r_n(x)=Np_n(x)=\frac{C_n(x)}{18^n/N}.
\]
Thus $r_n(x)>1$ precisely when $x$ has more than the average number of $n$-move solutions.

\subsection{Counting solutions}
\label{sec:words}
A short solution can account for many longer ones. For example, R2 can be replaced by R1R1 or R3R3, and R1L1 by L1R1. Number the axes (R,L), (U,D) and (F,B) from 1 to 3. Read a sequence of moves from left to right. A move starts a new block unless it is on the same axis as the last block, in which case it joins that block. Within a block, add the turn labels on each face modulo four, delete zero turns and put the faces in the order given above. Delete a block as soon as it becomes empty. For example,
\[
\text{R1L1U1U3R2}\quad\longrightarrow\quad\text{R3L1}.
\]
Since turns of opposite faces commute, the resulting \emph{reduced word} has the same effect as the original sequence. Each block is either a single move or a pair of moves, called a \emph{single} or a \emph{double}, respectively.

Let $W_n$ be the reduced word obtained by reversing and inverting the $n$ random moves. Before reduction these moves are again iid and uniform. Each word $w$ solves a unique configuration $x(w)$. Since $x(W_n)=X_n$,
\begin{equation}\label{eq:weight}
r_n(x)=\sum_{w:\,x(w)=x}\omega_n(w),\qquad
\omega_n(w)=N P(W_n=w),
\end{equation}
where the sum is over reduced words. Write $|w|$ for the number of moves in $w$.

To compute the weights, keep track of the sequence of block sizes. From the empty word all 18 moves start a single. Otherwise the numbers of moves giving each possible change are
\begin{center}
\begin{tabular}{lrrrr}
\toprule
Last block & Delete it & Keep its size & Change its size & Start a single\\
\midrule
Single & 1 & 2 & 3 & 12\\
Double & 0 & 4 & 2 & 12\\
\bottomrule
\end{tabular}
\end{center}
For example, after R1, the move R3 deletes the block, R1 and R2 keep it a single, and any turn of L makes it a double. Dividing by 18 gives the transition probabilities for the sequence of block sizes. Moreover, words with the same sequence are equally likely. This follows by induction on $n$, since each transition is reversed by the inverse move and the table therefore also counts the incoming transitions from each possible preceding sequence.

A given nonempty sequence with $a$ singles and $b$ doubles corresponds to
\[
3\times2^{a+b-1}\times6^a\times9^b
\]
words. There are three choices for the first axis, two for each subsequent axis, six ways to form a single and nine ways to form a double. Dividing the probability of the sequence by this number gives $P(W_n=w)$.

\subsection{A lower bound}
By the definition of $d_n$ in Section~\ref{sec_3}, for any fixed $A_n\subseteq\mathcal X$ we have
\[
d_n\geq L_n=P(X_n\in A_n)-P(X_\infty\in A_n).
\]
Equality holds for $A_n=A_n^*=\{x:r_n(x)>1\}$. We approximate $A_n^*$ using the solutions we can find in a short search.

For each $x$, let $\mathcal S(x)$ be the set of distinct reduced solutions found by a fixed search through length 18. Let $i=i(x)$ and $j=j(x)$ count those of length at most 17 and exactly 18, respectively, and let
\[
S_n(x)=\sum_{\substack{w\in\mathcal S(x)\\|w|\leq17}}\omega_n(w),\qquad
T_n(x)=\sum_{\substack{w\in\mathcal S(x)\\|w|=18}}\omega_n(w).
\]
The sum $R_n(x)=S_n(x)+T_n(x)$ is the contribution of the solutions found to \eqref{eq:weight}.

We also use the edge function in Section~\ref{sec_9}. For each edge $e$, label its stickers $a$ and $b$, initially on axes $i_e$ and $j_e$, respectively. Let $u_{e,k}(x)$ be $1$ if $a$ is on axis $k$, $-1$ if $b$ is on axis $k$, and $0$ otherwise. Put
\[
F(x)=\sum_e\big(u_{e,i_e}(x)-u_{e,j_e}(x)\big).
\]
For example, $F(o)=24$. Using a separate pilot sample, we chose
\begin{align*}
Q(x)&=1000S_{26}(x)+1350T_{26}(x)+40i+30j+7F(x),\\
A_{26}&=\{x:\text{some }w\in\mathcal S(x)\text{ has }|w|\leq16\}\cup\{x:Q(x)\geq600\}.
\end{align*}
The counts and the edge function help predict the contribution of the remaining solutions.

\subsection{An upper bound}
Write $y_+=\max\{y,0\}$. Since the total excess probability on $A_n^*$ equals the total shortfall on its complement,
\begin{equation}\label{eq:shortfall}
d_n=\sum_{x\in\mathcal X}(1/N-p_n(x))_+=\mathbb E[(1-r_n(X_\infty))_+].
\end{equation}
As $R_n(x)\leq r_n(x)$, replacing $r_n$ by $R_n$ already gives an upper bound. We can improve it by sampling longer solutions.

For example, to count solutions of length 19, choose a first move uniformly, apply it to $x$ and search for solutions of length 18 of the resulting cube. Keep only those that give a reduced word when preceded by the chosen move. Each reduced solution of length 19 has probability $1/18$ of having its first move chosen. We therefore multiply the total weight found by 18.

In general, for each $18<\ell\leq n$, split a reduced word of length $\ell$ into a prefix $u$ and a suffix $w$ of prescribed lengths. For a given prefix $u$, let $D_{n,\ell}(x,u)$ be the sum of $\omega_n(uw)$ over the distinct reduced solutions $uw$ found by a fixed suffix search. For each $\ell$, fix the number of draws $B_\ell=B_\ell(x)$ before sampling any prefixes. Conditional on $x$, each draw $U_{\ell t}$ has marginal probability $q_\ell(u)>0$ for each admissible prefix $u$. Set
\begin{equation}\label{eq:density}
\widehat r_n(x)=R_n(x)+
\sum_{\ell:\,B_\ell>0}\frac1{B_\ell}
\sum_{t=1}^{B_\ell}\frac{D_{n,\ell}(x,U_{\ell t})}{q_\ell(U_{\ell t})}.
\end{equation}
Let $\widetilde r_n(x)$ be the average of a fixed number of independent copies of $\widehat r_n(x)$ for the same $x$.

For fixed $x$ and $B_\ell>0$,
\[
\mathbb E\left[\frac{D_{n,\ell}(x,U_{\ell t})}{q_\ell(U_{\ell t})}\right]
=\sum_u D_{n,\ell}(x,u).
\]
Each reduced solution longer than 18 occurs at just one length $\ell$ and has a unique prefix of the prescribed size. Thus the sums on the right for different lengths, together with $R_n(x)$, count each solution at most once. All weights are nonnegative, so
\[
\mathbb E[\widetilde r_n(x)]=\mathbb E[\widehat r_n(x)]\leq r_n(x).
\]
Since $y\mapsto(1-y)_+$ is convex and nonincreasing, Jensen's inequality gives
\[
\mathbb E[(1-\widetilde r_n(x))_+]\geq
(1-\mathbb E[\widetilde r_n(x)])_+\geq(1-r_n(x))_+.
\]
Averaging over $x$ and using \eqref{eq:shortfall} gives
\[
d_n\leq U_n=\mathbb E[(1-\widetilde r_n(X_\infty))_+],
\]
where the expectation is over both the uniform configuration and the sampled prefixes.

For $U_{27}$, we use suffixes of length 18 and average four copies of \eqref{eq:density}. If $R_{27}(x)\geq1$, the shortfall is already zero and we sample no prefixes. Averaging before taking the positive part can only improve the bound, again by convexity.

\subsection{Monte Carlo estimates}
The simplest observations with means $L_{26}$ and $U_{27}$ are, respectively,
\[
\mathbf{1}_{A_{26}}(X_{26})-\mathbf{1}_{A_{26}}(X_\infty)
\qquad\text{and}\qquad
(1-\widetilde r_{27}(X_\infty))_+.
\]
We use the variance reduction methods in Appendix~\ref{app:experiments} and estimate both means by sample averages. Each observation for $L_{26}$ uses a 26-move scramble and an independent uniform cube. Each observation for $U_{27}$ uses eight uniform cubes and four additional groups of eight as controls. Within each experiment the observations are iid conditional on the data used to design it.
\begin{center}
\begin{tabular}{lrrrr}
\toprule
Bound & Sample size & Estimate & SE & Confidence bound\\
\midrule
$L_{26}$ & $104\,448$ & $0.2733$ & $0.0018$ & $L_{26}>0.259082$\\
$U_{27}$ & $4\,672$ & $0.2357$ & $0.0018$ & $U_{27}<0.249473$\\
\bottomrule
\end{tabular}
\end{center}
The last column gives simultaneous one-sided confidence bounds (Appendix~\ref{sec:confidence}). We therefore conclude, with confidence at least $1-10^{-13}$, that
\[
d_{26}\geq L_{26}>0.259082>1/4>0.249473>U_{27}\geq d_{27},
\]
and hence $t_\text{mix}=27$.

\begin{figure*}[ht]
\begin{center}
\centerline{\includegraphics[width=1\linewidth]{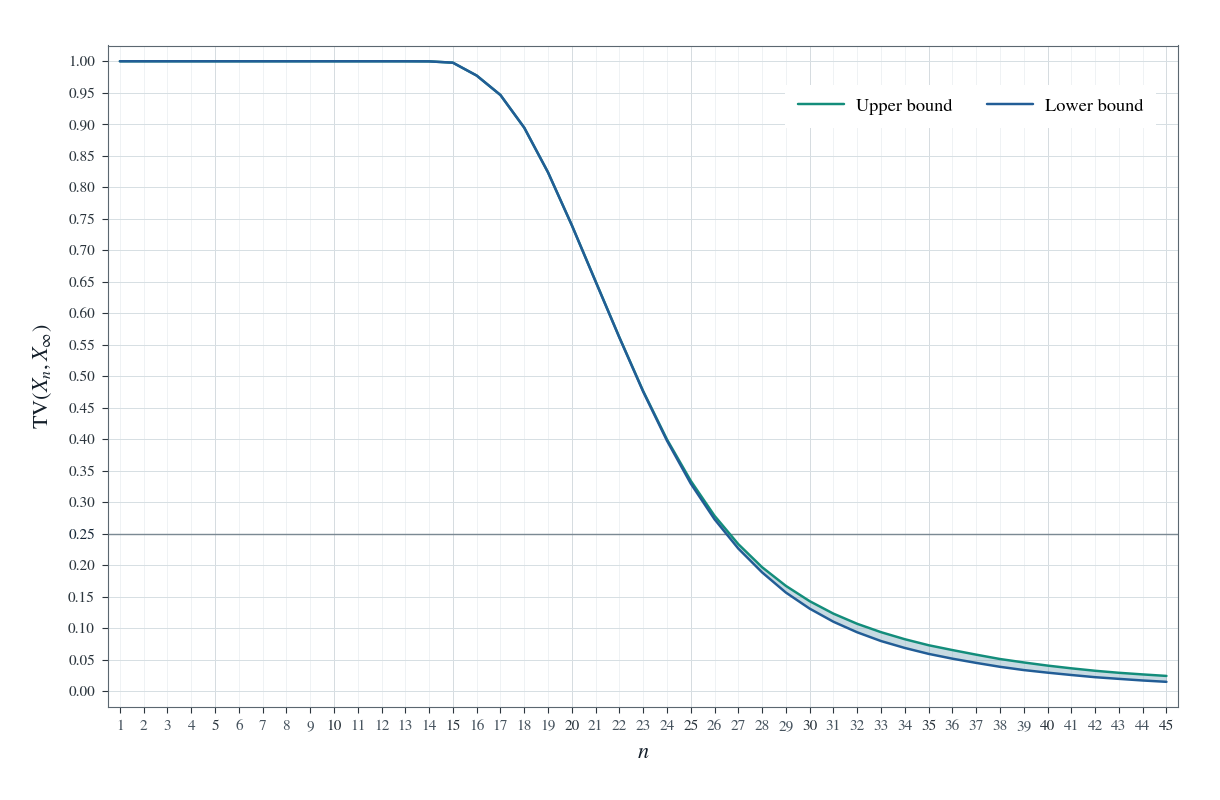}}
\caption{Bounds on $d_n$, exact through move 15. The shading shows the gap between the estimates. The plot uses the separate design in Appendix~\ref{sec:curves}, including at moves 26 and 27.}
\label{tv_decay}
\end{center}
\end{figure*}

Figure~\ref{tv_decay} shows the bounds on $d_n$ over the first 45 moves. For $1\leq n\leq15$, every configuration reachable in exactly $n$ moves has probability at least $18^{-n}>1/N$. Thus $d_n$ is the fraction of configurations unreachable in $n$ moves. For $16\leq n\leq45$, we estimate both bounds using the same sampling scheme across $n$. The two curves cross $1/4$ between moves 26 and 27.

\paragraph{Code and data.}
The spectral calculations, Monte Carlo code and data, and Lean proofs are available at \url{https://github.com/quyanlin/cubemix-27}.

\bibliographystyle{plainnat}
\bibliography{references}

\appendix
\section{Details of the proof of Theorem~\ref{thm_gap}}
\label{app:spectral}

We give the four-face restriction used in \eqref{eq:fourtest} and the eigenvalue count for the resulting six-face walk. All decimal thresholds below are exact. The matrix calculations use integers, with explicit bounds on the errors from rounding to a fixed grid.

\subsection{The four groups}
\label{sec:groups}
Number the axes (R,L), (U,D) and (F,B) from 1 to 3. Write $A_{i,+}$ and $A_{i,-}$ for the projections for the first and second faces on axis $i$, respectively. Let
\[
\bar A_i=(A_{i,+}+A_{i,-})/2,\qquad
\Delta_i=(A_{i,+}-A_{i,-})/2.
\]
Opposite faces commute, so $\bar A_i$ has eigenvalues in $\{0,1/2,1\}$ and $\bar A_i^2+\Delta_i^2=\bar A_i$. The table gives the groups generated by successively adding faces and the corresponding averages. In each row the transition operator is $P_T=(4S_T-I)/3$.
\begin{center}
\begin{tabular}{cllc}
\toprule
$T$ & Faces & $S_T$ & Index in next group\\
\midrule
$K$ & R,U & $(A_{\mathrm R}+A_{\mathrm U})/2$ & $2\,177\,280$\\
$L$ & R,L,U & $(\bar A_1+A_{\mathrm U})/2$ & $132$\\
$M$ & R,L,U,D & $(\bar A_1+\bar A_2)/2$ & $2\,048$\\
$G$ & All six & $(\bar A_1+\bar A_2+\bar A_3)/3$ & \\
\bottomrule
\end{tabular}
\end{center}

In $G$ the corner and edge permutations have the same parity, the corner twists sum to zero modulo three and the edge flips sum to zero modulo two. These conditions give exactly $N$ configurations. At an edge position missing axis $i$, order the two slots by axes $i+1,i+2$, with indices read cyclically. A quarter turn moving an edge interchanges two axes and reverses this order. Reversing the order at the four positions missing axis 3 therefore removes all flips from R, L, U and D. The first slot is now the one marked in Section~\ref{sec_9}.

In this convention $M$ preserves the marking, and $L$ in addition fixes the two edge positions outside R, L and U. In $K$ only six corners and seven edges move. Let $H\leq S_8$ be the corner permutation group generated by R and U, ignoring twists. Enumeration gives $|H|=120$. To check that these restrictions are exhaustive, we computed the orders from the permutations of the 48 movable stickers, successively fixing a sticker and multiplying the orbit sizes. The results are
\[
|K|=120\times3^5\times7!/2,\qquad
|L|=8!\times3^7\times10!/2,\qquad
|M|=8!\times3^7\times12!/2.
\]
Each order equals the number of configurations allowed by the stated restrictions, with the pieces outside the chosen faces fixed. In particular $M$ is the full stabilizer of the marking, and $G/M$ corresponds to all $2^{11}$ even sets of reversals.

We use complex unitary representations. A \emph{type} is an equivalence class of irreducible representations. By working outside a representation $W$ we mean excluding every copy of every type occurring in $W$. The regular representation permutes an orthonormal basis $(e_g)$ by left multiplication. It contains every type. Indeed, for a nonzero vector $v$ in an irreducible representation, the map $e_g\mapsto gv$ is onto and its adjoint embeds that representation in the regular one. Inversion interchanges the left and right conventions for the walk.

Let $C$ denote the permutation representation on the 24 corner stickers, $D$ the one on the $8!/120=336$ cosets of $H$ in $S_8$, and $E_{s,k}$ the one on ordered $k$-tuples of distinct edge positions among $s$ positions. A tensor product of two such actions acts on pairs of labels. Put
\[
W_3=(C\otimes E_{10,2})\oplus D,\qquad W_4=C\otimes E_{12,1}.
\]
We will use the following consequence of the induction argument in Section~\ref{sec_9}. If an irreducible representation of a group $G_1$ shares a type with $W$ on restriction to a subgroup $G_0$, it occurs in $\operatorname{Ind}_{G_0}^{G_1}W$. Indeed, the map $\Phi$ constructed there has a nonzero invariant image, hence is onto the irreducible representation, and $\Phi^*$ is injective.

\subsection{Reduction to the smaller representations}
\label{sec:reduction}
Let
\[
t=0.9165<11/12,\qquad \alpha=(1+3t)/4<15/16,\qquad
D_M=(\Delta_1^2+\Delta_2^2)/8.
\]
We use two comparisons, with matrix inequalities understood as inequalities of quadratic forms.
\begin{enumerate}
\item\label{it:L} On every $L$-type outside $W_3$, we have $P_L<tI$ (Appendices~\ref{sec:two} and~\ref{sec:transfer}).
\item\label{it:M} On $C\otimes E_{12,4}$ and $D\otimes E_{12,2}$ outside $W_4\oplus D$, we have $P_M<0.901I$. On the orthogonal complement of the constants in $D$, $S_M^2+D_M\leq\alpha S_M$ (Appendix~\ref{sec:morefaces}).
\end{enumerate}
We claim that on every $M$-type outside $W_4$,
\begin{equation}\label{eq:pure}
S_M^2+D_M\leq\alpha S_M.
\end{equation}
The four operators $S_T$ in \eqref{eq:fourtest} are $S_M\pm\Delta_1/2$ and $S_M\pm\Delta_2/2$. Thus
\[
\operatorname{av}_{T\in\mathcal T} S_T=S_M,\qquad
\operatorname{av}_{T\in\mathcal T} S_T^2=S_M^2+D_M.
\]
Since $\alpha<15/16$, \eqref{eq:pure} rules out \eqref{eq:fourtest} as required.

Fix such an $M$-type. If all four restrictions to three faces lie outside the corresponding copies of $W_3$, comparison~\ref{it:L} gives $0\leq S_T\leq\alpha I$. Averaging $S_T^2\leq\alpha S_T$ proves \eqref{eq:pure}. Otherwise our type occurs in
\[
\operatorname{Ind}_L^M W_3
\cong (C\otimes E_{12,4})\oplus(D\otimes E_{12,2}).
\]
Indeed, the coset records the ordered images of the two fixed edge positions, adding two labels to the edge tuple. The corner actions extend to $M$. Rotating or reflecting the cube gives equivalent representations for the other choices of omitted face.

The constants occur in $W_4$, so comparison~\ref{it:M} handles the types in $D$ directly. For the rest it gives $0\leq B=S_M\leq wI$, where $w=(1+3\times0.901)/4=0.92575$. Since $\Delta_i^2=\bar A_i-\bar A_i^2$ and the only possible eigenvalues of $\bar A_i$ are $0,1/2,1$, we have
\[
8D_M\leq B,\qquad 8D_M\leq I-B.
\]
Taking the weighted harmonic mean of the two upper bounds gives
\[
8D_M\leq 7B(I-B)(I+5B)^{-1}.
\]
Indeed, add $\epsilon I$ to all three matrices, invert, average with weights $1/7$ and $6/7$, invert again and let $\epsilon$ decrease to zero. It follows that $B^2+D_M\leq B g(B)$, where
\[
g(y)=y+\frac{7(1-y)}{8+40y}.
\]
This function is convex on $[0,w]$ and $\max\{g(0),g(w)\}<0.93730<\alpha$, proving \eqref{eq:pure}.

\subsection{Two faces}\label{sec:two}

To prove comparison~\ref{it:L}, we first bound the contribution from
large eigenvalues of the two-face walk. In the regular representation
of $K$, put
\[
 r=0.91635,\qquad Q=\mathbf{1}_{[r,1]}(P_K).
\]
We approximate the spectral projection $Q$ by a sum of thirteen
positive semidefinite matrices. This will allow us to study the effect of each term on the three-face walk by following a single vector.

\paragraph{Counting large eigenvalues.}
Let $R$ and $U$ denote clockwise quarter turns of the right and upper faces. Form a bipartite
graph with one edge from $g\langle R\rangle$ to $g\langle U\rangle$
for each $g\in K$. Let $T$ be the matrix of edge counts between the
two coset spaces. Using right multiplication for the walk, let $Z$
have as columns the normalized coset indicators, first for $R$ and
then for $U$. Each coset has four elements, so
\[
 ZZ^*=A_R+A_U,\qquad
 Z^*Z=\begin{pmatrix}I&T/4\\ T^*/4&I\end{pmatrix}.
\]
The two matrices have the same nonzero eigenvalues. Those above one
are $1+\sigma/4$ for positive singular values $\sigma$ of $T$.
Since $P_K=(2(A_R+A_U)-I)/3$, its eigenvalues above $1/3$ are
$(2+\sigma)/6$. In particular,
\[
 \operatorname{rank} Q=\#\{i:\lambda_i(TT^*)\geq u\},\qquad u=(6r-2)^2 .
\]
Left multiplication is transitive on each side of this graph. Thus $\operatorname{tr}((TT^*)^i)$ equals $|K|/4$ times the number of
closed walks of length $2i$ from a fixed vertex on the left.

To choose the nodes, put $Y=TT^*$ and compute the monic polynomial $p$ of degree 212 satisfying
$\operatorname{tr}((Y-uI)Y^i p(Y))=0$ for $0\leq i<212$.
We rounded the computed roots of $p$ to multiples of $10^{-64}$. The resulting 212 rational nodes are distinct, with 199 below $u$ and 13 above it.
Let $h$ be the polynomial of degree at most 424 satisfying
\[
 h(u)=1,\qquad h(y)=\mathbf{1}_{\{y>u\}},\quad h'(y)=0
 \quad\text{at each node }y .
\]
Then $h\geq\mathbf{1}_{[u,\infty)}$ on the real line. Indeed, $h'$ vanishes at all 212 nodes
and between consecutive interpolation points of equal value, including
between $u$ and the first node above it. These 423 distinct zeros
exhaust its degree and are simple. Since $h$ increases from the last
node below $u$ to $u$, the alternating signs of $h'$ make every node
a local minimum. Evaluating the trace from the closed-walk counts gives
\[
 \operatorname{rank}Q\le\operatorname{tr} h(TT^*)<4555.008,\qquad
 \operatorname{rank}Q\le4555.
\]

\paragraph{Locating the eigenspaces.}
For $j=0,\ldots,12$, let $\sigma_j$ be a unitary representation of $K$,
$\xi_j$ a vector in its space and $\gamma_j>0$. Identifying a group element with the corresponding operator in the regular representation, set
\[
 B_j=\frac{\gamma_j}{|K|}\sum_{g\in K}
   \operatorname{Re}\langle\xi_j,\sigma_j(g)\xi_j\rangle\,g,\qquad
 B=\sum_{j=0}^{12} B_j .
\]
Each $B_j$ is positive semidefinite, since its matrix in the regular
representation is a positive multiple of the real part of a Gram
matrix. Writing $\sigma_j(P_K)$ for the same average of moves in the representation $\sigma_j$, we have for every real function $f$ on the spectrum of $P_K$
\[
 \operatorname{tr}(f(P_K)B_j)=\gamma_j\langle\xi_j,f(\sigma_j(P_K))\xi_j\rangle.
\]
Indeed, $f(P_K)$ is a real polynomial in $P_K$ by interpolation,
and the regular trace equals $|K|$ times the coefficient of the
identity. For $j=0$ we take the trivial representation with
$\xi_0=\gamma_0=1$, so $B_0$ projects onto constants. For $j\ge1$,
the vectors $\xi_j$ are approximate eigenvectors at $s_j>r$.

Each of the twelve representations records at most two edge positions
and a corner label. The edge label is empty, a single position, an
unordered pair or an alternating pair (reversal changes the sign).
The corner label is a marked position or a twist character.
A character is specified by six
digits $q_i$ modulo three, up to adding a common digit. A move
transports these digits and contributes the phase
$\exp(2\pi\mathrm i\sum_i q_i t_i/3)$, where $t_i$ is the twist of
the piece leaving slot $i$. Two representations also include the sign
of the permutation of the two positions carrying the unique digit of
multiplicity two.

We use positive integer weights $\gamma_j$ and round each $s_j$ to a multiple of $10^{-15}$. We obtain $\xi_j$ by rounding both coefficients of each coordinate of a numerical unit eigenvector in the basis $1,e^{2\pi\mathrm i/3}$ to multiples of $2^{-50}$. We check the resulting approximation as follows.

For $y<r$ and $j\ge1$ we have $1\le (y-s_j)^2/(s_j-r)^2$.
The trace identity and the spectral theorem therefore give
\[
 \operatorname{tr}((I-Q)B)
 \le\sum_{j=1}^{12}\gamma_j
 \frac{\|(\sigma_j(P_K)-s_j I)\xi_j\|^2}{(s_j-r)^2}
 <1.21\cdot10^{-19}.
\]
Let $b_g$ be the coefficient of $g$ in $B$. These coefficients
are rational, since the real parts of the cube roots of unity are
rational and the vectors have coordinates in
$\mathbb Q(e^{2\pi\mathrm i/3})$. We sum their squares exactly, using
\[
 \operatorname{tr} B=\sum_j \gamma_j\|\xi_j\|^2,\qquad
 \operatorname{tr}(B^2)=|K|\sum_{g\in K} b_g^2 .
\]
Clearing denominators gives the exact comparison
$4555-2\operatorname{tr}B+\operatorname{tr}(B^2)<0$.
Writing $\|T\|_{\mathrm{HS}}^2=\operatorname{tr}(T^*T)$ for the squared Hilbert--Schmidt norm gives
\begin{equation}\label{eq:gram}
\begin{aligned}
 \norm{Q-B}_{2\to2}^2
 &\leq\|Q-B\|_{\mathrm{HS}}^2\\
 &=\operatorname{rank}Q-2\operatorname{tr}B+\operatorname{tr}(B^2)
   +2\operatorname{tr}((I-Q)B)<2.42\cdot10^{-19}.
\end{aligned}
\end{equation}

\subsection{Three faces}\label{sec:transfer}

In the regular representation of $L$, let $Q_L$ be the spectral projection of $P_L$ onto $[t,1]$ outside $W_3$. Right translations commute with $P_L$ and preserve the sum of all copies of each type. Thus the columns of $Q_L$ are right translates of its column at the identity, so we can write $Q_L=\sum_{g\in L}a_g g$. The coefficients are real since $P_L$ is real and the types in $W_3$ are closed under complex conjugation. Also $a_{g^{-1}}=a_g$ by self-adjointness.

In any unitary representation $\tau$ of $L$, the sum $\tau(Q_L)=\sum_g a_g\tau(g)$ is the spectral projection of $\tau(P_L)$ onto $[t,1]$ outside $W_3$. Indeed, every irreducible type occurs in the regular representation, and the sum acts identically up to equivalence on all copies of a given type.

In $\mathcal I_j=\operatorname{Ind}_K^L\sigma_j$, let $\zeta_j$ equal $\xi_j$ on the identity coset and zero elsewhere. Thus $\langle\zeta_j,\mathcal I_j(g)\zeta_j\rangle$ vanishes off $K$ and equals $\langle\xi_j,\sigma_j(g)\xi_j\rangle$ on $K$. Taking the coefficient of the identity in $Q_L B_j$ and writing $J=|L|/|K|$, we obtain
\begin{align*}
 \operatorname{tr}_L(Q_L B_j)
 &=J\gamma_j\sum_{h\in K}a_{h^{-1}}\operatorname{Re}
       \langle\xi_j,\sigma_j(h)\xi_j\rangle\\
 &=J\gamma_j\langle\zeta_j,\mathcal I_j(Q_L)\zeta_j\rangle.
\end{align*}
Since $\mathcal I_j(Q_L)$ is an orthogonal projection, the bound we need is
\begin{equation}\label{eq:induce}
 v_j=\operatorname{tr}_L(Q_L B_j)=J\gamma_j\|\mathcal I_j(Q_L)\zeta_j\|^2,\qquad
 \sum_{j=0}^{12}v_j<0.00030 .
\end{equation}
To see why this suffices, suppose $Q_L\ne0$ and let $v$ be a unit vector in its range.
Positivity gives $\langle v,Bv\rangle\le\operatorname{tr}_L(Q_LB)=\sum_jv_j$.
The regular representation of $L$ restricts to a direct sum of copies
of the regular representation of $K$. Thus~\eqref{eq:gram} and
$P_K\le rI+(1-r)Q$ give
\[
 \langle v,P_Kv\rangle
 \le r+(1-r)(10^{-9}+0.00030)<t .
\]
The reflection interchanging R and L preserves $P_L$ and the types in $W_3$, since it permutes the sticker and edge labels and replaces $H$ by a conjugate in $S_8$. Thus the same bound holds for the walk on L and U.
The two walks average to $P_L$, contradicting $\langle v,P_Lv\rangle\ge t$.
This proves comparison~\ref{it:L} subject to the bound in \eqref{eq:induce}.

\paragraph{Bounding a spectral projection.}
We use the same polynomial argument as in Section~\ref{sec_9}. Let $P_0$ be any of the transition operators and let $Q_0$ be its
spectral projection onto $[a,1]$ in a specified invariant subspace.
Choose $0<b<a$. For the Chebyshev polynomial $T_m$ put
\[
 x(y)=\frac{2y+1/3-b}{1/3+b},\qquad
 F_j=a^j T_m(x(a)).
\]
The map $x$ takes $[-1/3,b]$ onto $[-1,1]$. On $[a,1]$ the polynomial
$p(y)=y^f T_m(x(y))$ is at least $F_f$ for any integer $f\ge0$.
Thus for any matrix $V$ of input columns,
\[
 \|Q_0V\|_{\mathrm{HS}}\le F_f^{-1}\|Q_0p(P_0)V\|_{\mathrm{HS}}
 \le F_f^{-1}\|p(P_0)V\|_{\mathrm{HS}}.
\]
Since $Q_0$ commutes with $P_0$, subtracting vectors in $\ker Q_0$
at any stage preserves the projected result.

We evaluate $T_m$ by the three-term recurrence, then apply $P_0$
another $f$ times. Suppose the rounding error per entry is at most
$\epsilon$ at initialization and at each step. If the columns have
$n$ entries in total and $s$ is the final sum of their squared moduli,
then
\begin{equation}\label{eq:filter}
 \|Q_0 V\|_{\mathrm{HS}}\le
 \frac{\sqrt{s}}{F_f}
 +\epsilon\sqrt n
 \left(1+\frac{m(m+1)}2+\sum_{j=1}^f F_j^{-1}\right).
\end{equation}
To bound each error on an eigenspace with $y\ge a$, divide its
contribution by $p(y)$. The initial error has multiplier one.
An error at Chebyshev step $i\ge1$ has multiplier
$U_{m-i}(x(y))/T_m(x(y))\le m-i+1$, where $U$ denotes the polynomial
of the second kind. This follows from the hyperbolic formulas for
$T_m$ and $U_{m-i}$ at $x(y)\ge1$. An error at the $j$th subsequent
step has multiplier at most $1/F_j$. Summing the norm bounds
gives~\eqref{eq:filter}. The computations use integer arithmetic
on a fixed grid. With grid spacing $1/B$, rounding to the nearest grid point gives $\epsilon=1/(2B)$ for real entries. Rounding both coefficients of $u+v e^{2\pi\mathrm i/3}$ gives $\epsilon=1/B$, which we use throughout the three-face calculation.

\paragraph{Application to the three-face walk.}
We apply~\eqref{eq:filter} to~\eqref{eq:induce} with $a=t$. A coset
of $K$ in $L$ is determined by the corner permutation coset, the two
inactive corner twists and the ordered positions of the three
additional edges. This gives $336\cdot9\cdot720=J$ possibilities.

For $j=0,\ldots,6$ we induce directly from $K$. The subtractions for $j=0,1,2,3$ use linear maps $T$ from $W_3$ to the space of $\sigma_j$ satisfying $T(kw)=\sigma_j(k)Tw$ for $k\in K$. Each such map gives
\[
 \Phi_T w=\sum_{gK\in L/K}[g,T(g^{-1}w)].
\]
Replacing $g$ by $gk$ multiplies the second coordinate by $\sigma_j(k)^{-1}$, leaving the summand unchanged. Reindexing the cosets gives $\mathcal I_j(f)\Phi_T w=\Phi_T(fw)$ for $f\in L$. Thus $\mathcal I_j(Q_L)\Phi_T=\Phi_T W_3(Q_L)=0$.

We specify the maps that give the subtracted vectors by linear combination. Write $w(c,z;e_1,e_2)$ for the coordinate at sticker $z$ of corner $c$ and edge positions $e_1,e_2$. For $j=0$, read the coordinate of $D$ at $H$ or a sticker on an inactive corner. For $j=1$, the output is indexed by a marked active corner $c$ and edge $e$. Read an inactive sticker or sum over the three stickers at $c$. Choose distinct $e_1,e_2$ from the three additional edges fixed by $K$, also allowing $e$ for $j=1$. These maps commute with $K$ since it fixes the inactive labels and permutes the marked positions.

For $j=2,3$ use the same edge choices as for $j=1$ and set
\[
 (Tw)(c,e)=\sum_{z=0}^2\omega^z w(c,z;e_1,e_2),\qquad \omega=e^{2\pi\mathrm i/3}.
\]
If $k\in K$ sends $(c,z)$ to $(kc,z+t_c(k))$, changing the summation index gives
$(T(kw))(kc,ke)=\omega^{t_c(k)}(Tw)(c,e)$, exactly the phase in $\sigma_j$. The use of $g^{-1}w$ in $\Phi_T$ gives the inverse phase $\omega^{-t_c(g)}$.

For $7\le j\le12$, let $K'$ also allow the two inactive corners to twist in place. Their twists can be chosen independently, with the active twists keeping the total zero. Recording the two inactive twists gives a surjection onto $(\mathbb Z/3\mathbb Z)^2$ with kernel $K$, so $[K':K]=9$.
Normalize the six active digits of the twist character by subtracting
a common digit. For $j=7,8$ subtract the digit occurring four times,
for $j=9$ the absent digit, and for $j=10,11,12$ the unique digit
occurring three times. This choice is invariant under permutations
of the active corners.

The two additional digits give nine extensions of $\sigma_j$ to $K'$.
Their matrix coefficients agree on $K$ and average to zero on
$K'\setminus K$ by character orthogonality. Hence the coefficient
of $\zeta_j$ in the induction from $K$ equals the average of the
corresponding coefficients in the nine inductions from $K'$.
Evaluating at $Q_L$ replaces the squared norm in~\eqref{eq:induce}
by the mean of nine squared norms, retaining the factor $J\gamma_j$.
We bound each by using the full spectral projection onto $[t,1]$.
The parameters in \eqref{eq:filter} are as follows. The last row takes precedence when both additional digits are zero.
\begin{center}
\begin{tabular}{lrrrr}
\toprule
Term & $b$ & $m$ & $f$ & $B$\\
\midrule
$j=0$ & $999/1099$ & 86 & 30 & $2^{54}$\\
$j=1,\ldots,6$ & $999/1099$ & 86 & 30 & $2^{50}$\\
$j=7,\ldots,12$ & $31/35$ & 42 & 20 & $2^{49}$\\
$j=7,8$, zero extension & $249/277$ & 124 & 8 & $2^{49}$\\
\bottomrule
\end{tabular}
\end{center}
The resulting bounds are
\[
 \sum_{j=0}^6v_j<0.000025,\qquad
 \sum_{j=7}^{12}v_j<0.000264.
\]
The sum is less than $0.00030$, as required in \eqref{eq:induce}.

\subsection{The four- and six-face computations}\label{sec:morefaces}

With $V=I$ in~\eqref{eq:filter}, the squared left side is
$\|Q_0\|_{\mathrm{HS}}^2=\operatorname{rank}Q_0$. We evaluate one column
per symmetry orbit and weight its squared norm by the orbit size.
The verification checks that the symmetries preserve both the walk
and the spaces used for subtraction.

\paragraph{Four faces.}
Take $a=0.901$, $b=996/1108$, $m=108$, $f=0$ and $B=2^{40}$. On $C\otimes E_{12,4}$ we subtract functions of a corner
sticker and a single marked edge. On $D\otimes E_{12,2}$ we subtract
functions of the corner coset alone and functions of one marked
edge alone. All these functions have types in $W_4\oplus D$.
The following bounds on the rank for $[0.901,1]$ therefore apply outside $W_4\oplus D$. Both ranks must be zero.

\begin{center}
\begin{tabular}{@{}lrrr@{}}
\toprule
Representation & Dimension & Column orbits & Upper bound on rank\\
\midrule
$C\otimes E_{12,4}$ & $285\,120$ & 255 & $0.01150$\\
$D\otimes E_{12,2}$ & $44\,352$ & 768 & $0.00189$\\
\bottomrule
\end{tabular}
\end{center}

For $D$ itself, put $C_\phi=4A_\phi$ and $R_*=\sum_\phi C_\phi$ for the four
faces. Write $\mathbf J$ for the all-ones matrix. Then
\begin{align*}
 &512(\alpha S_M-S_M^2-D_M)+\mathbf J\\
 &\qquad=32\alpha R_*-2R_*^2-(C_R-C_L)^2-(C_U-C_D)^2+\mathbf J .
\end{align*}
Exact symmetric elimination on this $336\times336$ matrix gives
288 positive pivots and 48 zero rows. Thus the matrix is positive
semidefinite. On the orthogonal complement of the constants the last
term vanishes, proving~\eqref{eq:pure} on this subspace and completing comparison~\ref{it:M}.

\paragraph{Six faces.}
The action on the corner sticker and the edge position extends to $G$ by ignoring edge flips. Thus
\[
[g,w]\longmapsto gw\otimes e_{gM}
\]
identifies $\operatorname{Ind}_M^G W_4$ with the tensor product of this extension and the permutation representation on $G/M$. For the calculation we measure reversals from the cyclic order of the edge slots in Appendix~\ref{sec:groups}. This changes the origin by an even set of four positions.

If a move permutes the edge positions by $\pi$ and reverses the slots at a set $D'$ of destination positions, it acts by $E\mapsto\pi E\triangle D'$. Consequently, the function $\chi_Z(E)=(-1)^{|E\cap Z|}$ is sent to
\[
(-1)^{|\pi Z\cap D'|}\chi_{\pi Z}.
\]
Complementary sets $Z$ give the same function since $|E|$ is even. For two distinct, noncomplementary sets, toggling one position in their symmetric difference and one outside it reverses the sign of the product. This proves orthogonality. Taking one set from each complementary pair gives $2^{11}$ functions, hence a basis.

Let $e$ be the distinguished edge position. Choose $|Z|\leq6$, breaking ties in favor of the set containing $e$. Then $k=|Z|$ and $h=\mathbf{1}_{\{e\in Z\}}$ are invariant since $e$ and $Z$ are permuted together. The 12 possible pairs $(k,h)$ give blocks of dimensions
\[
24\times12\times\binom{11}{k-h},\qquad
0\leq k\leq6,\quad h\in\{0,1\},\quad 0\leq k-h\leq5.
\]

For $k=0$ we remove the constants. For $k=1$ the singleton in $Z$ moves as an edge position with a sign change whenever the two slots are reversed. At a position missing axis $m$, the score for axis $i$ in Section~\ref{sec_9}, with the axes relabeled, has coefficient
\[
z_m^{(i)}=\mathbf{1}_{\{i=m+1\}}-\mathbf{1}_{\{i=m+2\}}
\]
in the cyclic order. The three vectors $z^{(i)}$ span the plane $z_1+z_2+z_3=0$. They give two independent $8/9$ eigenvectors in each of the two blocks with $k=1$. For $k\geq2$ we use the entire block.

Finally, taking $a=\rho$, $b=7/8$, $m=42$, $f=0$ and $B=2^{38}$ in \eqref{eq:filter} gives the polynomial calculation in Section~\ref{sec_9}. In fact $x(\rho)=3707/3625$. The upper bound on the rank for $[\rho,1]$ after the stated removals is less than $0.00483$ in every block.

\section{Details of the Monte Carlo experiments}
\label{app:experiments}

\subsection{Sampling}
We model the random bits as independent and fair. To sample $X_\infty$, we permute the corners and edges independently and uniformly, interchanging two fixed edges if the parities disagree. Each allowed pair of permutations has exactly two preimages. We choose seven corner twists and eleven edge flips independently and uniformly. The zero-sum constraints determine the remaining two orientations.

The short search considers increasing lengths through 18 and keeps at most 32 distinct reduced solutions per length. After processing each length, we stop if the list for that length has reached 32. We also stop at lengths up to 15 if the list is nonempty, and at length 16 if it contains at least six solutions or one with at least three doubles. Each suffix search keeps at most 96 distinct solutions compatible with the prefix. The final recursive search is limited to $20\,000\,000$ node visits per length or suffix query. We checked the length, reduction and effect of each retained solution on the stickers.

\paragraph{Lower bound.}
For each independent pair $(X_{26},X_\infty)$ we apply the same search to the two cubes in random order. Write $A=A_{26}$. A fixed function $g(W_{26})\in[0,1]$ predicts $\mathbf{1}_A(X_{26})$ from the length and number of doubles of the reduced inverse scramble. The recurrence in Section~\ref{sec:words} gives $\mathbb E g(W_{26})$ exactly. Our observation is
\[
H=\mathbf{1}_A(X_{26})-\mathbf{1}_A(X_\infty)
-g(W_{26})+\mathbb E g(W_{26})+F(X_\infty)/100.
\]
At any given position, the two orientations of a uniform edge are equally likely. Hence $\mathbb E F(X_\infty)=0$ and $\mathbb E H=L_{26}$. Since $|F|\leq24$, we have $H\geq-2.24$.

\paragraph{Upper bound.}
For a given $x$, write $R=R_{27}(x)$ and $j=j(x)$. In each trial of \eqref{eq:density} we use the first applicable row below. The entries give the numbers of draws for prefix lengths 1 through 9.
\begin{center}
\begin{tabular}{lrrrrrrrrr}
\toprule
Condition & 1 & 2 & 3 & 4 & 5 & 6 & 7 & 8 & 9\\
\midrule
$R\geq1$ & 0 & 0 & 0 & 0 & 0 & 0 & 0 & 0 & 0\\
$R\geq0.4$ or $j\geq14$ & 4 & 4 & 4 & 4 & 3 & 2 & 2 & 1 & 1\\
$R\geq0.25$ or $j\geq10$ & 8 & 8 & 8 & 7 & 6 & 4 & 3 & 2 & 1\\
Otherwise & 12 & 12 & 12 & 11 & 9 & 6 & 4 & 2 & 1\\
\bottomrule
\end{tabular}
\end{center}
For length one, we sample first moves uniformly without replacement. For longer prefixes, we draw independent reduced words of total length $\ell$ with probabilities proportional to $(9/4)^b$, where $b$ counts doubles. Summing over the completions of $u$ gives $q_\ell(u)$.

To estimate $(1-\widetilde r_{27}(x))_+$, we often need just one trial. For $R<1$, let $D_t=1-\widehat r_{27,t}(x)$ for four independent trials $t=1,\ldots,4$. Choose a sign $\sigma\in\{-1,1\}$ from $x$ and the initial search before sampling any prefixes. Let
\[
S_\pm=\sum_{t=1}^4(\pm D_t)_+,\qquad K=\#\{t:\sigma D_t>0\}.
\]
Use the observation
\[
Z(x)=\begin{cases}
(D_1)_+,&\sigma D_1\leq0,\\
(D_1)_+-\min(S_+,S_-)/K,&\sigma D_1>0.
\end{cases}
\]
Only the second case requires the other three trials. It occurred in 489 of the $4\,672$ groups. By exchangeability each trial is equally likely to be first. Exactly $K$ choices incur the subtraction, and if $K=0$ then $\min(S_+,S_-)=0$. Averaging over the four choices gives
\[
\frac{S_+-\min(S_+,S_-)}4
=\left(\frac14\sum_{t=1}^4 D_t\right)_+
=(1-\widetilde r_{27}(x))_+.
\]
For $R\geq1$ take $Z(x)=0$. Thus $\mathbb E Z(X_\infty)=U_{27}$.

For each group of eight independent uniform cubes $x_1,\ldots,x_8$, use the short searches to compute adjustments $u_i$ with $\sum_i u_i=0$ and $u_i\leq0.04+\min(1,R_{27}(x_i))$. Then choose $J$ uniformly from $\{1,\ldots,8\}$, independently of the group. Our observation is
\[
V=Z(x_J)+u_J+C.
\]
For a fixed predictor of the shortfall, let $c_0$ be its average over the original group and $c_1,\ldots,c_4$ its averages over four new independent groups of eight uniform cubes. We average the four differences $c_i-c_0$, each clipped to $[-0.1,0.1]$, to obtain $C$. Each difference has a symmetric distribution. Hence $\mathbb E C=\mathbb E u_J=0$ and $\mathbb E V=U_{27}$. Since $Z(x_J)\leq(1-R_{27}(x_J))_+$, we have $V\leq1.14$.
The two adjustments reduce the sample standard deviation from $0.2102$ for $Z(x_J)$ to $0.1224$ for $V$, a reduction in variance of $66\%$.

\subsection{Confidence bounds}
\label{sec:confidence}
We fixed the rule for $H$ using a separate pilot sample. We used the first $16\,384$ pairs to estimate $L_{26}$ and to design $V$. We fixed the rule for $V$ before examining the remaining pairs. Only uniform cubes from subsequent pairs and fresh controls enter the estimate of $U_{27}$. We extended each sample in batches until the SE, computed as the sample standard deviation divided by the square root of the sample size, was at most $0.0018$.

To allow for this stopping rule, we use confidence bounds valid at all sample sizes. For $0.18\leq t\leq0.28$, set $\Delta_i(t)=H_i-t$ for testing $L_{26}\leq t$ and $\Delta_i(t)=t-V_i$ for testing $U_{27}\geq t$. In each case let
\[
M_m(t)=\frac1{|\Lambda|}\sum_{\lambda\in\Lambda}
\prod_{i=1}^m(1+\lambda\Delta_i(t)),\qquad M_0(t)=1.
\]
The two prespecified sets $\Lambda_H$ and $\Lambda_V$ satisfy
\begin{align*}
1000\Lambda_H&=\{4,8,\ldots,32\}\cup\{40,50,60,75,100\},\\
1000\Lambda_V&=\{40,80,\ldots,200\}\cup\{250,300,350\}\cup\{400,460,\ldots,1000\}.
\end{align*}
All factors are positive by the bounds on $H$ and $V$. Under the corresponding null hypothesis, the conditional mean of $\Delta_i(t)$ given the design and the preceding observations in that experiment is nonpositive. Thus each product is a nonnegative supermartingale, as is their average. By Ville's inequality \citep[Section~2.5]{ramdas2023game}, for each fixed $0<\alpha<1$,
\[
P\{\sup_m M_m(t)\geq2/\alpha\}\leq\alpha/2.
\]

On a grid of spacing $10^{-6}$, take the largest $t$ for which the lower process $M_m^H(t)$ has reached $2/\alpha$ by the end of sampling and the smallest such $t$ for the upper process $M_m^V(t)$. We round $H_i$ down and $V_i$ up to multiples of $10^{-14}$ and round products down. Since $M_m^H(t)$ decreases in $t$, any false rejection requires a crossing at the smallest grid point at least $L_{26}$. Similarly, a false rejection for $M_m^V(t)$ requires a crossing at the largest grid point at most $U_{27}$. The union bound gives simultaneous coverage of at least $1-\alpha$ even though the experiments share uniform cubes.

Before extending the samples we chose to report the largest integer $j$ for which the two limits at level $1-10^{-j}$ lie strictly on the desired sides of $1/4$. For each fixed $j$, reporting $j$ or higher requires both crossings at that level by nesting. We obtained $j=13$. At the reported endpoints, both maxima exceed $2\times10^{13}$, with
\[
 M_{103\,685}^H(0.259082)>2.0042\times10^{13},\qquad
 M_{4\,661}^V(0.249473)>2.0083\times10^{13}.
\]

\subsection{The decay curves}
\label{sec:curves}
To obtain the exact values in Figure~\ref{tv_decay}, we count the configurations reachable in exactly $n$ moves. For $n=1$ there are 18. For $2\leq n\leq15$, we sum the counts at distances $0$ through $n$ in \citet[Table~5.1]{rokicki2013diameter}, since any turn can be split into two and $o$ is reachable in two moves.

For the remaining points we used a separate sample, shared across $16\leq n\leq45$. Let $m_n(x)$ predict the contribution of solutions longer than 18 from the piece positions, orientations and short solutions. We used
\[
A_n=\{x:R_n(x)+m_n(x)\geq1\},\qquad
\widetilde r_n(x)=\widehat r_n(x)
\]
with a fixed predictor and a 15-move suffix for every $\ell>18$ in \eqref{eq:density}. In particular, the plot uses a different event at move 26 and a single trial with a shorter suffix at move 27. The data used for the curves do not enter the confidence calculation in Appendix~\ref{sec:confidence}.

\section{Lean verification}
\label{app:lean}
We used Lean 4.19.0 with Mathlib. The proofs were checked by the Lean kernel.

For Theorem~\ref{thm_gap}, we formalized the 18 moves, the $8/9$ eigenfunction and the deduction of the spectral gap and the TV decay rate from the finite calculations in Appendix~\ref{app:spectral}. The Lean proof takes the required properties of the group actions and the results of the matrix computations as hypotheses in \texttt{SpectralCertificate}. We checked these inputs separately, including the closed-walk counts, matrix identities and rounding bounds.

For the bounds in Section~\ref{sec_27}, we verified the solution-counting identity, the reduction and weight formulas, and the inequalities for the search and sampling schemes used at 26 and 27 moves. We also verified the expectations and one-sided bounds for $H$ and $V$ under the stated sampling assumptions, and the implication
\[
L_{26}>1/4,\quad U_{27}\leq1/4\quad\Longrightarrow\quad t_\text{mix}=27.
\]
This part is independent of the spectral computation. The Monte Carlo estimates and the confidence calculation in Appendix~\ref{sec:confidence} were checked separately outside Lean.

\end{document}